\documentclass[11pt]{article}
\usepackage{todonotes, amssymb, amsfonts, anyfontsize, bbm, mathtools, amsthm, acronym, multicol, url, graphicx, multirow, mathrsfs, xcolor, textcomp, manyfoot, booktabs, algorithm, algorithmicx, comment, algpseudocode, listings, subcaption, bm, hyperref, dsfont, amsmath, amsfonts}
\usepackage{hyperref}
\usepackage{geometry}
\usepackage[bb=boondox]{mathalfa}
\usepackage{authblk}
\usepackage{caption}
\usepackage{tikz} 
\newcommand{\K}{\mathbf{K}}
\newcommand{\R}{\mathcal{R}}
\theoremstyle{plain}
\newtheorem{theorem}{Theorem}

\newtheorem{proposition}{Proposition}
\newtheorem{lemma}{Lemma}
 
\newtheorem{corollary}{Corollary}
\usepackage{appendix}
\begin{document}
%=================================================
\title{\textbf{An Explicit Formula for the Covariogram of the Reuleaux Triangle}} 
%---
\author[]{Manvel Gasparyan\thanks{Corresponding author: \href{mailto:manvel.gasparyan@ugent.be}{manvel.gasparyan@ugent.be}}}
%---
\affil[]{{\footnotesize Center for Biosystems and Biotech Data Science, Ghent University Global Campus, Incheon, Republic of Korea}}
%=================================================
\date{}
\maketitle
%=================================================
\vspace{-1.5cm}
%=================================================
\begin{abstract}
\noindent For a planar convex body $\K$, its covariogram $g_\K(x)$ is defined as the area of the intersection $\K\cap(\K+x)$, where $\K+x$ denotes the translation of $\K$ by the vector $x\in\mathbb{R}^2$. To the best of our knowledge, no closed-form expression for the covariogram of the Reuleaux triangle has previously been derived. In this paper, we obtain an explicit closed-form formula for the covariogram of the Reuleaux triangle $\R_h$ of width $h$. We describe the geometric decomposition of its support and derive the formula using Green's theorem. We show that $g_{\R_h}$ is $C^1$ but not $C^2$ away from the origin and characterize its asymptotic behavior near the boundary of its support. In particular, it vanishes quadratically in all but six directions parallel to the sides of $\R_h$, where the order of vanishing is $3/2$. As a consequence, the orientation-dependent chord-length distributions of $\R_h$ are piecewise algebraic. \\[5pt]
%=================================================
%=================================================
\end{abstract}
%================================================= 
\section{Introduction}
\label{sec1:definition}
%-------------------------------------
Let $\K\subset\mathbb{R}^2$ be a convex body, that is, a compact convex set with non-empty interior. The \emph{covariogram} of $\K$ is the function
%------------------
\begin{equation}\label{eq:covariogram}
  g_\K(x)=\lambda_2\bigl(\K\cap(\K+x)\bigr),
  \qquad x\in\mathbb{R}^2,
\end{equation}
%------------------
where $\lambda_2$ denotes area and $\K+x$ is the translation of $\K$ by $x$. The covariogram was introduced by Matheron~\cite{Matheron1975} and is also known as the \emph{set covariance}~\cite{Serra1982}. Equivalently, $g_\K=\mathbb{1}_\K*\mathbb{1}_{-\K}$, so that $g_\K/\lambda_2(\K)^2$ is the probability density of $X-Y$ for two independent random points $X$ and $Y$ uniformly distributed in $\K$.
%-----------------------------------------

\medskip

%-----------------------------------------
The covariogram is even, satisfies $g_\K(0)=\lambda_2(\K)$, and is positive precisely in the interior of the difference body $\Delta\K=\K-\K$. It also encodes the chord length distributions of $\K$. More precisely, for a unit vector $u$,
%-----------------------------------------
\begin{equation}
\label{eq:chordrelation}
  -\frac{\partial}{\partial r}g_\K(ru)
  =\lambda_1(\K|u^\perp)\bigl(1-F_\K(u,r)\bigr),
  \qquad r\geq0,
\end{equation}
%-----------------------------------------
where $F_\K(u,\cdot)$ is the distribution function of the length of a chord of $\K$ parallel to $u$~\cite{Matheron1975,Nagel1993,GasparyanOhanyan2013}, and $\K|u^\perp$ denotes the orthogonal projection of $\K$ onto the hyperplane $u^\perp$. Thus, an explicit covariogram provides, in particular, explicit chord length distributions in every direction.
%-----------------------------------------

\medskip

%-----------------------------------------
The covariogram is a fundamental object in stochastic geometry and mathematical morphology~\cite{Matheron1975,Serra1982,ChiuEtAl2013}. It also plays a central role in the \emph{covariogram problem}: whether $g_\K$ determines a convex body up to translations and reflections. In the plane, the answer is affirmative for all convex bodies~\cite{AverkovBianchi2009}; see~\cite{Bianchi2018,Gardner2006} for surveys. These structural results, however, do not generally provide explicit formulas for $g_\K$.
%-----------------------------------------

\medskip

%-----------------------------------------
Explicit covariograms are known for several important classes of convex bodies. For a disk of radius $\rho$,
%------------------------
\begin{equation}
\label{eq:disk}
  g_\K(x)
  =2\rho^2\cos^{-1}\left(\frac{|x|}{2\rho}\right)
  -\frac{|x|}{2}\sqrt{4\rho^2-|x|^2},
  \qquad |x|\leq 2\rho,
\end{equation}
%------------------------
and the corresponding formula for ellipses follows by a linear change of variables. For convex polygons, the covariogram is piecewise quadratic, with explicit formulas available for several families including triangles, parallelograms, and regular polygons~\cite{GasparyanOhanyan2013,GasparyanOhanyan2014,HarutyunyanOhanyan2009,Basel2014}. For convex bodies with curved boundaries, obtaining a closed formula is substantially more involved because the combinatorial structure of $\K\cap(\K+x)$ changes as $x$ varies.
%-----------------------------------------

\medskip

\begin{figure}[ht]
\centering
\begin{tikzpicture}[scale=4]
  \def\RT{(0.5,-0.288675) arc[start angle=0,end angle=60,radius=1] arc[start angle=120,end angle=180,radius=1] arc[start angle=240,end angle=300,radius=1] -- cycle}
  % (a) the Reuleaux triangle and its notation
  \begin{scope}
    \draw[thick] \RT;
    \draw[dashed] (0,0.57735) -- (-0.5,-0.288675) -- (0.5,-0.288675) -- cycle;
    \draw[<->] (0,0.57735) -- node[right] {$h$} (0,-0.42265);
    \fill (0,0.57735) circle (0.6pt) node[above] {$A$};
    \fill (-0.5,-0.288675) circle (0.6pt) node[left] {$B$};
    \fill (0.5,-0.288675) circle (0.6pt) node[right] {$C$};
    \node at (0,-0.56) {$\Gamma_A$};
    \node at (0.52,0.31) {$\Gamma_B$};
    \node at (-0.52,0.31) {$\Gamma_C$};
    \node at (0,-0.85) {(a)};
  \end{scope}
  % (b) a translate and the intersection
  \begin{scope}[shift={(1.9,0)}]
    \begin{scope}
      \clip \RT;
      \fill[gray!30,shift={(0.306,0.257)}] \RT;
    \end{scope}
    \draw[thick] \RT;
    \draw[dashed,shift={(0.306,0.257)}] \RT;
    \fill (0,0) circle (0.6pt);
    \draw[->] (0,0) -- node[below right,inner sep=1pt] {$x$} (0.306,0.257);
    \node at (0.15,-0.85) {(b)};
  \end{scope}
\end{tikzpicture}
\caption{(a) The Reuleaux triangle $\R_h$ of width $h$; its boundary arc $\Gamma_V$ is centred at the vertex $V$ of the equilateral triangle $ABC$ (dashed), and the segment from $A$ to the midpoint of $\Gamma_A$ has length $h$. (b) $\R_h$, its translate $\R_h+x$ (dashed) and their intersection (shaded), whose area is the covariogram $g_{\R_h}(x)$.}
\label{fig:reuleaux}
\end{figure}
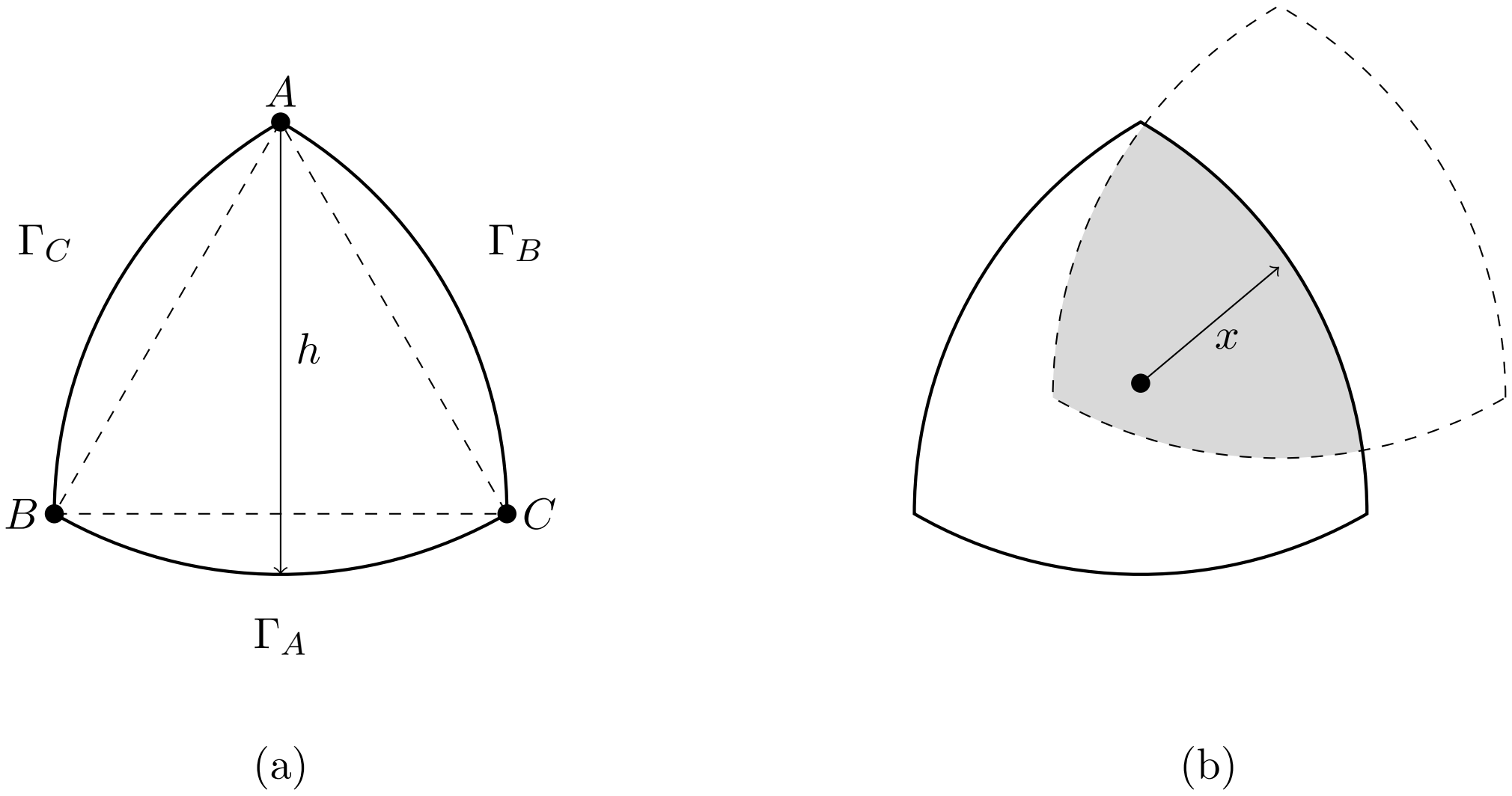

%-----------------------------------------
In this paper, we consider the Reuleaux triangle. Given an equilateral triangle with vertices $A$, $B$, and $C$ and side length $h$, the \emph{Reuleaux triangle} $\R_h$ is the intersection of the three closed disks of radius $h$ centered at $A$, $B$, and $C$~\cite{Reuleaux1875}; see Figure~\ref{fig:reuleaux}(a). Its boundary consists of three circular arcs of radius $h$, and $\R_h$ has constant width $h$. To the best of our knowledge, its covariogram has not previously been computed in closed form.

%------------------------
%------------------------

\medskip

%-----------------------------------------
The Reuleaux triangle provides a particularly interesting example because its difference body is the disk of radius $h$: $\R_h-\R_h=D(0,h)$. Consequently, the support of $g_{\R_h}$ is the same as that of the covariogram of a disk of diameter $h$. Moreover, by~\eqref{eq:chordrelation}, the radial derivative at the origin is $-h$ in every direction for both bodies. Thus the support and the first-order behavior at the origin do not distinguish the two covariograms, while their behavior away from the origin is substantially different.
%-----------------------------------------

\medskip
%-----------------------------------------

Our main result gives an explicit closed-form formula for $g_{\R_h}$. The support, which is the disk of radius $h$, is partitioned into six lens-shaped petals and six curvilinear triangles. According to the region containing $x$, the intersection $\R_h\cap(\R_h+x)$ (see Figure~\ref{fig:reuleaux}(b)) is bounded by either four or three circular arcs. Using Green's theorem, we express the area of each such intersection in terms of lens areas and an affine function of $x$, leading to the closed-form formula in Theorem~\ref{thm:main}.

\medskip

We further study the regularity and boundary behavior of the covariogram. We show that $g_{\R_h}$ is $C^1$ but not $C^2$ away from the origin. Near the boundary of its support, it vanishes quadratically in all but six directions parallel to the sides of $\R_h$; in these six exceptional directions, the order of vanishing is $3/2$. We then use~\eqref{eq:chordrelation} to obtain the orientation-dependent chord length distributions of $\R_h$ as explicit piecewise algebraic functions.

%=================================================
\section{Preliminaries}
\label{sec2:preliminaries}
%-------------------------------------

We collect the notation and basic facts used throughout the paper. Throughout, $\langle x,y\rangle$ and $|x|$ denote the Euclidean inner product and norm in $\mathbb{R}^2$, respectively, and $x\times y=x_1y_2-x_2y_1$. We write $S^1$ for the unit circle, $D(c,\rho)=\{x\in\mathbb{R}^2:|x-c|\leq\rho\}$, and $\mathbb{B}=D(0,1)$. For $t\in\mathbb{R}$, let $e(t)=(\cos t,\sin t)$; we shall repeatedly use the elementary identities
%------------------------------------
\begin{equation}
\label{eq:etrig}
  e(a)\times e(b)=\sin(b-a),
  \qquad
  e(a)-e(b)=2\sin\frac{a-b}{2}\,e\Bigl(\frac{a+b}{2}+\frac\pi2\Bigr),
  \qquad a,b\in\mathbb{R}.
\end{equation}
%------------------------------------
For $u\in S^1$, we write $u'=(-u_2,u_1)$ for the vector obtained by rotating $u$ counterclockwise by $\pi/2$. For a convex body $\K$, its support function is $h_\K(u)=\max_{z\in\K}\langle z,u\rangle$.

%-------------------------------------
\subsection{Basic properties of the covariogram}
\label{subsec2:covariogram}
%-------------------------------------

Let $\K\subset\mathbb{R}^2$ be a convex body. We first record the invariance properties of its covariogram.
%------------------------------------
\begin{lemma}\label{lem:invariance}
Let $t\in\mathbb{R}^2$, $h>0$, and let $\tau$ be an orthogonal linear map of $\mathbb{R}^2$. Then, for every $x\in\mathbb{R}^2$,
%------------------------------------
\begin{enumerate}
    \item[(i)] $g_{\K+t}(x)=g_{-\K}(x)=g_\K(x)=g_\K(-x)$, \smallskip
    \item[(ii)] $g_{h\K}(x)=h^2g_\K(x/h)$, \smallskip
    \item[(iii)] if $\tau\K=\K+t$, then $g_\K(\tau x)=g_\K(x)$.
\end{enumerate}
%------------------------------------
\end{lemma}
%------------------------------------
\begin{proof}
The first identity follows from translation invariance of area and from
%-----------------------------------------
\[
\K\cap(\K-x)=\bigl(\K\cap(\K+x)\bigr)-x,
\]
%-----------------------------------------
while reflection in the origin gives $g_{-\K}=g_\K$. The scaling identity follows from
%-----------------------------------------
\[
h\K\cap(h\K+x)=h\bigl(\K\cap(\K+x/h)\bigr).
\]
%-----------------------------------------
Finally, if $\tau\K=\K+t$, then
%-----------------------------------------
\begin{equation*}
\tau\bigl(\K\cap(\K+x)\bigr)=(\K+t)\cap(\K+t+\tau x)=\bigl(\K\cap(\K+\tau x)\bigr)+t,
\end{equation*}
%-----------------------------------------
and $\tau$ preserves area.
\end{proof}
%------------------------------------
\medskip
%------------------------------------
\begin{lemma}\label{lem:support}
The difference body  $\Delta\K=\K-\K$ is a convex body symmetric about the origin, with support function $h_{\Delta\K}(u)=h_\K(u)+h_\K(-u)$. Moreover, $g_\K(x)>0$ if and only if $x\in\operatorname{int}\Delta\K$. In particular, if $\K$ has constant width $h$, then $\Delta\K=D(0,h)$.
\end{lemma}
%------------------------------------
\begin{proof}
The formula for the support function follows from the additivity of support functions under Minkowski addition and $h_{-\K}(u)=h_\K(-u)$. Moreover, $\K$ and $\K+x$ have an intersection of positive area if and only if their interiors intersect, which is equivalent to $x\in\operatorname{int}\K-\operatorname{int}\K=\operatorname{int}\Delta\K$. If $\K$ has constant width $h$, then $h_{\Delta\K}(u)=h$ for every $u\in S^1$, and hence $\Delta\K=D(0,h)$.
\end{proof}
%------------------------------------

\medskip

%------------------------------------

We next recall the relation between the covariogram and chord lengths. Fix $u\in S^1$. Every $z\in\mathbb{R}^2$ can be written uniquely as $z=yu'+su$, where $y=\langle z,u'\rangle$ and $s=\langle z,u\rangle$. Let $I_u=\{\langle z,u'\rangle:z\in\K\}$, which is a compact interval of length $\lambda_1(\K|u^\perp)$. For $y\in I_u$, write $\K\cap(yu'+\mathbb{R}u)=\{yu'+su:b_u(y)\leq s\leq f_u(y)\}$, and define the chord length function $\ell_u(y)=f_u(y)-b_u(y)$.

\medskip

%-------------------------------------------
\begin{lemma}
\label{lem:chords}
For every $u\in S^1$ and $r\geq0$, 
%-------------------------------------------
\begin{equation}
\label{eq:chordintegral}
g_\K(ru)=\int_{I_u}\bigl(\ell_u(y)-r\bigr)_+\,dy.
\end{equation}
%-------------------------------------------
Consequently, $r\mapsto g_\K(ru)$ is convex and non-increasing on $[0,\infty)$, and
%-------------------------------------------
\begin{equation*}
\frac{d^+}{dr}g_\K(ru)=-\lambda_1\bigl(\{y\in I_u:\ell_u(y)>r\}\bigr).
\end{equation*}
%-------------------------------------------
If $F_\K(u,\cdot)$ denotes the orientation-dependent chord length distribution function of $\K$, then
%-------------------------------------------
\begin{equation}
\label{eq:chordrelation-right}
-\frac{d^+}{dr}g_\K(ru)=\lambda_1(\K|u^\perp)\bigl(1-F_\K(u,r)\bigr).
\end{equation}
%-------------------------------------------
\end{lemma}
%-------------------------------------------
\begin{proof}
The intersection of $\K$ and $\K+ru$ with the line $yu'+\mathbb{R}u$ is a segment of length $(\ell_u(y)-r)_+$. Integrating these lengths over $I_u$ gives \eqref{eq:chordintegral}. The convexity and monotonicity follow directly from the integrand. Differentiating from the right gives
%-------------------------------------------
\begin{equation*}
\frac{d^+}{dr}g_\K(ru)=-\lambda_1\bigl(\{y\in I_u:\ell_u(y)>r\}\bigr),
\end{equation*}
%-------------------------------------------
and the last identity follows from the definition of $F_\K(u,\cdot)$.
\end{proof}
%-------------------------------------------
\subsection{The Reuleaux triangle}
\label{subsec2:reuleaux}
%-------------------------------------

Let $A$, $B$, and $C$ be the vertices of an equilateral triangle with side length $h>0$. The corresponding \emph{Reuleaux triangle} is
%------------------------------------
\begin{equation*}
\R_h=D(A,h)\cap D(B,h)\cap D(C,h).
\end{equation*}
%------------------------------------
Its boundary consists of three circular arcs of radius $h$, each subtending an angle $\pi/3$. The Reuleaux triangle has constant width $h$, and therefore $\Delta\R_h=D(0,h)$. Its area and perimeter are
%------------------------------------
\begin{equation}
\label{eq:reuleauxarea}
\lambda_2(\R_h)=\frac12(\pi-\sqrt3)h^2,
\qquad
\operatorname{per}(\R_h)=\pi h.
\end{equation}
%------------------------------------
The symmetry group of $\R_h$ is the dihedral group of order six. For $V\in\{A,B,C\}$, let $\Gamma_V=\R_h\cap\partial D(V,h)$ denote the circular arc of $\partial\R_h$ centered at $V$.
%------------------------------------

\medskip

%------------------------------------
By Lemma~\ref{lem:invariance}(ii), $g_{\R_h}(x)=h^2g_{\R_1}(x/h)$, so it suffices to consider the case $h=1$. We therefore fix
%------------------------------------
\begin{equation*}
A=\left(0,\frac{1}{\sqrt3}\right),
\qquad
B=\left(-\frac12,-\frac{1}{2\sqrt3}\right),
\qquad
C=\left(\frac12,-\frac{1}{2\sqrt3}\right),
\end{equation*}
%------------------------------------
and write $\R=\R_1=D(A,1)\cap D(B,1)\cap D(C,1), \qquad g=g_\R$. For $w_k=e\left(\frac{k\pi}{3}\right)$, $k\in\mathbb{Z}/6\mathbb{Z}$, we have $A-B=w_1$, $B-C=w_3$, $C-A=w_5$. Thus $w_0,\ldots,w_5$ are the six unit directions parallel to the sides of $ABC$. In these coordinates, the three boundary arcs are
%------------------------------------
\begin{eqnarray}
\label{eq:arcs}
\Gamma_A=\{A+e(\theta):4\pi/3\leq\theta\leq5\pi/3\};\,\,
\Gamma_B=\{B+e(\theta):0\leq\theta\leq\pi/3\};\,\,
\Gamma_C=\{C+e(\theta):2\pi/3\leq\theta\leq\pi\}.
\end{eqnarray}
%------------------------------------
The corresponding normal cones at the vertices are
%------------------------------------
\begin{eqnarray}
\label{eq:normalcones}
N_A=\{e(\theta):\pi/3\leq\theta\leq2\pi/3\}; 
N_B=\{e(\theta):\pi\leq\theta\leq4\pi/3\}; \quad
N_C=\{e(\theta):5\pi/3\leq\theta\leq2\pi\}.
\end{eqnarray}
%=================================================
\section{Regions bounded by arcs of equal radius}
\label{sec3:boundedregions}
%-------------------------------------

Since $\R=D(A,1)\cap D(B,1)\cap D(C,1)$, every translate $\R+x$ is also an intersection of three closed unit disks. Hence, for every $x\in\mathbb{R}^2$,
%------------------
\begin{equation}
\label{eq:sixdisks}
  \R\cap(\R+x)
  =D(A,1)\cap D(B,1)\cap D(C,1)
   \cap D(A+x,1)\cap D(B+x,1)\cap D(C+x,1).
\end{equation}
%------------------
Thus $\R\cap(\R+x)$ is a disk-polygon with at most six boundary arcs. In this section we derive general formulas for the area and corner angles of disk-polygons; these formulas will be used in Section~\ref{sec5:proof}.
%-------------------------------------------

\medskip

%-------------------------------------
A \emph{disk-polygon} is a set of the form $\Omega=\bigcap_{j=1}^mD(c_j,1)$, where $m\ge2$, the centres $c_1,\dots,c_m$ are pairwise distinct, and $\Omega$ has non-empty interior. Then $\Omega$ is a convex body whose boundary consists of finitely many arcs of the circles $\partial D(c_j,1)$. We label these arcs $\sigma_1,\dots,\sigma_n$, $n\ge2$, in counterclockwise order, so that $\sigma_k$ is an arc of $\partial D(c_k,1)$ from $p_k$ to $p_{k+1}$, with indices taken modulo $n$, and consecutive arcs lie on different circles, $c_{k-1}\ne c_k$. The points $p_1,\dots,p_n$ are the \emph{corners} of $\Omega$. Since $\Omega\subset D(c_k,1)$, the outer unit normals of $\Omega$ and of $D(c_k,1)$ coincide at the interior points of $\sigma_k$. Hence $\sigma_k$ is traversed counterclockwise around its centre, and
%------------------
\begin{equation}
\label{eq:arcparam}
  \sigma_k=\{c_k+e(s):\ \alpha_k\le s\le\alpha_k+\theta_k\},
  \qquad
  p_k=c_k+e(\alpha_k),\quad
  p_{k+1}=c_k+e(\alpha_k+\theta_k),
\end{equation}
%------------------
where $\alpha_k\in\mathbb{R}$ and $\theta_k\in(0,2\pi)$ is the \emph{central angle} of $\sigma_k$. The outer unit normal of $\Omega$ at $c_k+e(s)$, $\alpha_k<s<\alpha_k+\theta_k$, is $e(s)$.
%------------------

\medskip

%------------------
%------------------
\begin{lemma}
\label{lem:diskpolygon}
Let $\Omega$ be a disk-polygon with arcs $\sigma_1,\dots,\sigma_n$ as above.
%------------------
\begin{enumerate}
%------------------
\item[(i)] Its area is given by
%------------------
\begin{equation}
\label{eq:areaformula}
  %---
  \lambda_2(\Omega) =\dfrac12\sum_{k=1}^n\Bigl(\theta_k+c_k\times(p_{k+1}-p_k)\Bigr)
  =\dfrac12\sum_{k=1}^n p_k\times p_{k+1}
   +\dfrac12\sum_{k=1}^n\bigl(\theta_k-\sin\theta_k\bigr).
\end{equation}
%------------------
Both expressions are unchanged if all centers and corners are translated by the same vector.
%------------------
\item[(ii)] If $\varepsilon_k\in(0,\pi)$ denotes the exterior angle of $\Omega$ at the corner $p_k$, then
%------------------
\begin{equation}
\label{eq:turning}  \sum_{k=1}^n\theta_k+\sum_{k=1}^n\varepsilon_k=2\pi.
\end{equation}
%------------------
\item[(iii)] Write $c_k-c_{k-1}=d_k\,e(\omega_k),\qquad d_k>0$, and set $\mu_k=\sin^{-1}\left(d_k/2\right)$. Then $d_k<2$, $\mu_k\in(0,\pi/2)$, and
%------------------
\begin{equation}\label{eq:corner}
  \varepsilon_k=2\mu_k,\qquad
  p_k=c_{k-1}+e\Bigl(\omega_k+\frac\pi2-\mu_k\Bigr) =c_k+e\Bigl(\omega_k+\frac\pi2+\mu_k\Bigr).
\end{equation}
%------------------
In particular, $\varepsilon_k$ is the angle under which the segment $[c_{k-1},c_k]$ is seen from $p_k$.
%------------------
\end{enumerate}
\end{lemma}
%------------------
%------------------
\begin{proof}
(i)  Green's theorem gives:
%------------------
\begin{equation*}
\lambda_2(\Omega)=\frac12\oint_{\partial\Omega}z\times dz.
\end{equation*}
%------------------
On $\sigma_k$, use the parametrization $z(s)=c_k+e(s)$ from \eqref{eq:arcparam}. Since $z'(s)=e(s+\frac\pi2)$ and, by \eqref{eq:etrig},
%------------------
\begin{equation*}
  z(s)\times z'(s)
  =c_k\times e\Bigl(s+\frac\pi2\Bigr)+1,
\end{equation*}
%------------------
integration over $[\alpha_k,\alpha_k+\theta_k]$ gives  $\theta_k+c_k\times(p_{k+1}-p_k)$. Summing over $k$ yields the first expression in \eqref{eq:areaformula}. Moreover, by \eqref{eq:etrig},
%------------------
\begin{equation*}
  p_k\times p_{k+1}
  =c_k\times(p_{k+1}-p_k)+\sin\theta_k,
\end{equation*}
%------------------
which gives the second expression. Translation invariance follows from
%------------------
\begin{equation*}
  \sum_{k=1}^n(p_{k+1}-p_k)=0.
\end{equation*}
%------------------
\medskip
%------------------
(ii) Along each arc $\sigma_k$ the outer unit normal turns
counterclockwise through $\theta_k$, while at the corner $p_k$ it turns
through $\varepsilon_k$. Since the outer unit normal of a convex body
makes one complete turn around $S^1$,
%-------------------------------------------
\begin{equation*}
\sum_{k=1}^n\theta_k+\sum_{k=1}^n\varepsilon_k=2\pi.
\end{equation*}
%------------------
\medskip
%------------------

(iii) Let $e(\beta)=p_k-c_{k-1}$ and $e(\gamma)=p_k-c_k$ be the outer unit normals of $\sigma_{k-1}$ and $\sigma_k$ at $p_k$. Then $\gamma=\beta+\varepsilon_k$ modulo $2\pi$, and the second identity in \eqref{eq:etrig} gives
%------------------
\begin{equation*}
  c_k-c_{k-1}
  =e(\beta)-e(\beta+\varepsilon_k)
  =2\sin\frac{\varepsilon_k}{2}\,
   e\Bigl(\beta+\frac{\varepsilon_k}{2}-\frac\pi2\Bigr).
\end{equation*}
%------------------
Hence $d_k=2\sin\frac{\varepsilon_k}{2}<2$, and therefore $\varepsilon_k=2\mu_k$. Substituting $\mu_k=\varepsilon_k/2$ gives the two expressions for $p_k$ in \eqref{eq:corner}.
\end{proof}

%------------------
%------------------
\medskip
%------------------
%------------------
The area formula above involves the central angles of the boundary arcs. For
intersections of unit disks, these angles can be expressed in terms of the
distances between their centres. The following elementary lens-area formula
will be used to eliminate the corresponding angles and to describe the
contribution of pairs of intersecting disks.
%------------------

\begin{lemma}
\label{lem:lens}
For $0\le d\le2$ let
%------------------
\begin{equation}
\label{eq:lens}
  L(d)=2\cos^{-1}\left(\frac d2\right)-\frac d2\sqrt{4-d^2}.
\end{equation}
%------------------
The function $L$ has the following properties.
%------------------
\begin{enumerate}
  \item[(a)] If $c,c'\in\mathbb{R}^2$ and $|c-c'|=d\in[0,2]$, then $\lambda_2\bigl(D(c,1)\cap D(c',1)\bigr)=L(d)$.
  \item[(b)] If $d=2\sin\mu$ with $\mu\in[0,\pi/2]$, then $L(d)=\pi-2\mu-\sin2\mu$; equivalently, $\mu+\frac12\sin2\mu=\frac12\bigl(\pi-L(2\sin\mu)\bigr)$.
  \item[(c)] $L$ is continuous on $[0,2]$ and smooth on $[0,2)$, with $L'(d)=-\sqrt{4-d^2}$. In particular, $L$ is strictly decreasing, and $L(0)=\pi$, $L(1)=\frac{2\pi}3-\frac{\sqrt3}2$, $L(2)=0$.
  \item[(d)] $L(2-\varepsilon)=\frac43\,\varepsilon^{3/2}+O(\varepsilon^{5/2})$ as $\varepsilon\downarrow0$.
\end{enumerate}
%------------------
\end{lemma}
%------------------
%------------------
\begin{proof}
%------------------
%------------------
\noindent (b) If $d=2\sin\mu$, then $\cos^{-1}\left(\frac d2\right)=\frac\pi2-\mu$ and $\frac d2\sqrt{4-d^2}=2\sin\mu\cos\mu=\sin2\mu$.

\medskip

\noindent (a) For $d=0$ both sides equal $\pi$, and for $d=2$ both vanish. Let $0<d<2$ and $\mu=\sin^{-1}\left(\frac d2\right)$. Since area is invariant under isometries, we may assume $c=0$ and $c'=d\,e(0)$. The lens $\Omega=D(0,1)\cap D(c',1)$ is a disk-polygon with the two corners $p_\pm=(\sin\mu,\pm\cos\mu)$; its boundary consists of the arc of $\partial D(0,1)$ from $p_-$ to $p_+$ and the arc of $\partial D(c',1)$ from $p_+$ to $p_-$, both of central angle $\pi-2\mu$. By Lemma~\ref{lem:diskpolygon}(i),
%---------------
\begin{equation*}
  \lambda_2(\Omega)=\frac12\Bigl(2(\pi-2\mu)+0\times(p_+-p_-)+c'\times(p_--p_+)\Bigr)=\pi-2\mu-2\sin\mu\cos\mu,
\end{equation*}
%-------------------------
which equals $L(d)$ by (b).

\medskip

\noindent (c) Differentiating \eqref{eq:lens} gives
%-----------------
\begin{equation*}
  L'(d)=-\frac{2}{\sqrt{4-d^2}}-\frac12\sqrt{4-d^2}+\frac{d^2}{2\sqrt{4-d^2}}=-\sqrt{4-d^2}
\end{equation*}
%----------------------
for $0\le d<2$; the values of $L$ at $0$, $1$ and $2$ follow from \eqref{eq:lens}. Geometrically, $-L'(d)$ is the length of the common chord of the two circles.

\medskip

\noindent(d) By (c), $L(2-\varepsilon)=\int_{2-\varepsilon}^2\sqrt{4-t^2}\,dt=\int_0^\varepsilon\sqrt{s(4-s)}\,ds$, and $\sqrt{s(4-s)}=2\sqrt s+O(s^{3/2})$ as $s\downarrow0$.
\end{proof}
%------------------
%------------------

\medskip

%------------------
%------------------

Combining Lemmas~\ref{lem:diskpolygon} and~\ref{lem:lens}, we obtain a formula for the area of a disk-polygon that involves only the centres of its boundary arcs. This formula is the main tool of Section~\ref{sec5:proof}.

\begin{lemma}
\label{lem:centres}
Let $\Omega$ be a disk-polygon whose boundary arcs, in counterclockwise order, lie on the circles $\partial D(c_1,1)$, $\dots$, $\partial D(c_n,1)$, as in Lemma~\ref{lem:diskpolygon}. Then
%------------------
\begin{equation}
\label{eq:centres}
\lambda_2(\Omega)=\frac12\sum_{k=1}^n\Bigl(L\bigl(|c_k-c_{k-1}|\bigr)+c_{k-1}\times c_k\Bigr)-\frac{(n-2)\pi}{2} .
\end{equation}
%------------------
In other words, $\lambda_2(\Omega)$ is the signed area of the polygon $c_1\cdots c_n$ plus half the sum of the areas of the lenses $D(c_{k-1},1)\cap D(c_k,1)$, minus $(n-2)\pi/2$.
\end{lemma}
%------------------
\begin{proof}
By Lemma~\ref{lem:diskpolygon}(iii), $p_k=c_{k-1}+e(\omega_k+\frac\pi2-\mu_k)$, where $c_k-c_{k-1}=d_ke(\omega_k)$ and $d_k=2\sin\mu_k$, so by \eqref{eq:etrig}
%------------------
\begin{equation*}
  (c_{k-1}-c_k)\times p_k=c_{k-1}\times(c_k-c_{k-1})-d_k\,e(\omega_k)\times e\bigl(\omega_k+\tfrac\pi2-\mu_k\bigr)=c_{k-1}\times c_k-\sin2\mu_k .
\end{equation*}
%------------------
Summation by parts gives $\sum_kc_k\times(p_{k+1}-p_k)=\sum_k(c_{k-1}-c_k)\times p_k=\sum_k\bigl(c_{k-1}\times c_k-\sin2\mu_k\bigr)$, and $\sum_k\theta_k=2\pi-2\sum_k\mu_k$ by \eqref{eq:turning} and \eqref{eq:corner}. Hence the first expression in \eqref{eq:areaformula} yields
%------------------
\begin{equation*}
  \lambda_2(\Omega)=\pi-\sum_{k=1}^n\Bigl(\mu_k+\frac12\sin2\mu_k\Bigr)+\frac12\sum_{k=1}^nc_{k-1}\times c_k ,
\end{equation*}
%------------------
and \eqref{eq:centres} follows from Lemma~\ref{lem:lens}(b).
\end{proof}
%------------------

\medskip

For example, the arcs of $\R$ are centred at $B$, $C$, $A$, consecutive centres are at distance $1$, and $A\times B+B\times C+C\times A=\frac{\sqrt3}2$ is twice the area of the triangle $ABC$; so \eqref{eq:centres} gives $\lambda_2(\R)=\frac32L(1)+\frac{\sqrt3}4-\frac\pi2=\frac12(\pi-\sqrt3)$, in accordance with \eqref{eq:reuleauxarea}. For $n=2$, \eqref{eq:centres} reduces to Lemma~\ref{lem:lens}(a).
%------------------

\medskip

%------------------
In Section~\ref{sec5:proof}, Lemma~\ref{lem:centres} reduces the computation of $g$ to listing the centers of the boundary arcs of $\R\cap(\R+x)$ in counterclockwise order, which is done in Proposition~\ref{prop:structure}. Consecutive centers are at distance $1$, $|x|$, $|x+w_k|$ or $|x+w_{k+1}|$, and this is the origin of the lens areas in Theorem~\ref{thm:main}.
%=================================================

\section{The intersection \texorpdfstring{$\R\cap(\R+x)$}{R∩(R+x)}}
\label{sec4:intersection}
%-------------------------------------

In this section we determine the boundary arcs of $\R\cap(\R+x)$ for $0<|x|<1$. By symmetry, it suffices to let $x$ range over a sector of angle $\pi/6$.

%-------------------------------------
\subsection{Symmetries and the decomposition of the support}
\label{subsec4:symmetry}
%-------------------------------------

Let $\kappa$ be the rotation by $\pi/3$ about the origin, let $\tau_0$ be the reflection in the line $\mathbb{R}w_0$, and let $G$ be the group generated by $\kappa$ and $\tau_0$. Thus $G$ is the dihedral group of order $12$; it consists of the rotations by multiples of $\pi/3$ and of the reflections in the six lines $\mathbb{R}e(j\pi/6)$, $j=0,\dots,5$, and $\kappa w_k=w_{k+1}$, $\tau_0w_k=w_{-k}$ for all $k$. Let
%------------------
\begin{equation}
\label{eq:sector}
  \mathcal{S}=\{re(\varphi):\ r\ge0,\ \pi/3\le\varphi\le\pi/2\}
\end{equation}
%------------------
be the closed sector between the direction $w_1$ of the side $AB$ and the direction $e(\pi/2)$ of the vertex~$A$.

\begin{lemma}
\label{lem:symmetry}
The covariogram $g$ and the sets $\R\cap(\R+x)$ have the following properties.
\begin{enumerate}
  \item[(a)] $g(x)>0$ if $|x|<1$, and $g(x)=0$ if $|x|\ge1$.
  \item[(b)] For every $\gamma\in G$ and $x\in\mathbb{R}^2$, the set $\R\cap(\R+\gamma x)$ is the image of $\R\cap(\R+x)$ under an isometry of $\mathbb{R}^2$; in particular, $g(\gamma x)=g(x)$.
  \item[(c)] For every $x\in\mathbb{R}^2$ there is $\gamma\in G$ with $\gamma x\in\mathcal{S}$.
\end{enumerate}
\end{lemma}

\begin{proof}
\noindent (a) follows from Lemma~\ref{lem:support}, because $\Delta\R=D(0,1)$.

\medskip

\noindent (b) The symmetries of the triangle $ABC$ fix its centroid, the origin, so they are orthogonal linear maps $\sigma$ with $\sigma\R=\R$, and $\R\cap(\R+\sigma x)=\sigma\bigl(\R\cap(\R+x)\bigr)$. Moreover, $\R\cap(\R-x)=\bigl(\R\cap(\R+x)\bigr)-x$. Hence the first assertion of (b) holds for every $\gamma$ in the group generated by $-\mathrm{id}$ and the symmetries of $ABC$. This group is $G$: the symmetries of $ABC$ are the rotations by multiples of $2\pi/3$ and the reflections in the lines $\mathbb{R}e(\pi/2)$, $\mathbb{R}e(7\pi/6)$, $\mathbb{R}e(11\pi/6)$ through the vertices, and composing them with $-\mathrm{id}$, the rotation by $\pi$, yields the rotations by odd multiples of $\pi/3$ and the reflections in the perpendicular lines $\mathbb{R}w_0$, $\mathbb{R}w_2$, $\mathbb{R}w_1$. The second assertion follows because isometries preserve area.

\medskip

\noindent (c) The six reflection axes of $G$ divide the plane into twelve closed sectors of angle $\pi/6$, which are permuted transitively by $G$, and $\mathcal{S}$ is one of them.
\end{proof}

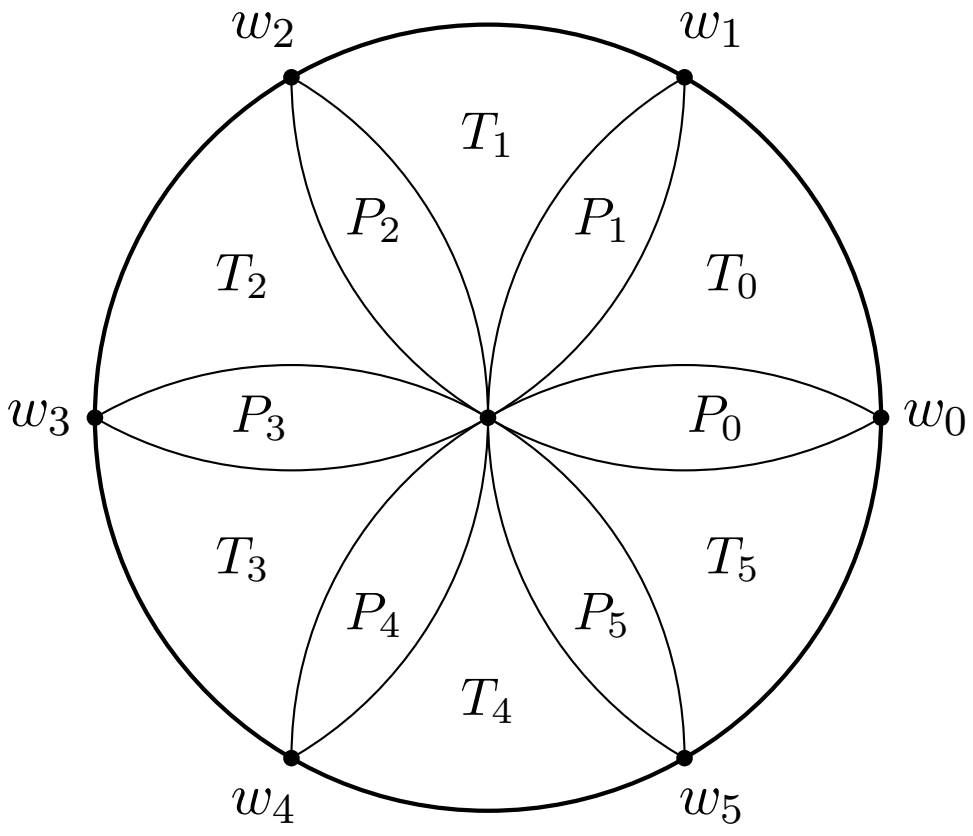
\begin{figure}[ht]
\centering
\begin{tikzpicture}[scale=2.6]
  \begin{scope}
    \clip (0,0) circle (1);
    \foreach \k in {0,...,5} \draw[thin] (\k*60:1) circle (1);
  \end{scope}
  \draw[thick] (0,0) circle (1);
  \foreach \k in {0,...,5} {
    \fill (\k*60:1) circle (0.6pt);
    \node at (\k*60:1.14) {$w_{\k}$};
    \node at (\k*60:0.58) {\small $P_{\k}$};
    \node at (\k*60+30:0.72) {\small $T_{\k}$};
  }
  \fill (0,0) circle (0.6pt);
\end{tikzpicture}
\caption{The petals $P_k$ and the curvilinear triangles $T_k$, which decompose the support $\mathbb{B}$ of $g$.}
\label{fig:petals}
\end{figure}

The six circles $|x-w_k|=1$ pass through the origin and divide $\mathbb{B}$ into twelve pieces (Figure~\ref{fig:petals}): the \emph{petals}
%------------------
\begin{equation*}
  P_k=\bigl\{x\in\mathbb{R}^2:\ |x-w_{k-1}|\le1,\ |x-w_{k+1}|\le1\bigr\},\qquad k\in\mathbb{Z}/6\mathbb{Z},
\end{equation*}
%------------------
which are lenses with tips $0$ and $w_k$, and the \emph{curvilinear triangles}
%------------------
\begin{equation*}
T_k=\overline{\bigl(\Sigma_k\cap\mathbb{B}\bigr)\setminus\bigl(P_k\cup P_{k+1}\bigr)},
  \qquad \Sigma_k=\{sw_k+tw_{k+1}:\ s,t\ge0\},
\end{equation*}
%------------------
which have vertices $0$, $w_k$, $w_{k+1}$ and are bounded by arcs of the circles $|x-w_{k-1}|=1$, $|x|=1$ and $|x-w_{k+2}|=1$. If $|c|=1$ and $|z-c|\le1$, then $\langle z,c\rangle\ge|z|^2/2\ge0$; hence $P_k$ lies in the cone $\{se(t):\ s\ge0,\ |t-k\pi/3|\le\pi/6\}$, the interior of $\Sigma_k$ meets no petal other than $P_k$ and $P_{k+1}$, and the twelve pieces cover $\mathbb{B}$ and have pairwise disjoint interiors. Since $\kappa w_k=w_{k+1}$ and $\tau_0w_k=w_{-k}$, we have
%------------------
\begin{equation}
\label{eq:permute}
  \kappa(P_k)=P_{k+1},\qquad \kappa(T_k)=T_{k+1},\qquad \tau_0(P_k)=P_{-k},\qquad \tau_0(T_k)=T_{-k-1},
\end{equation}
%------------------
so that $G$ permutes the petals and permutes the curvilinear triangles. For $x=re(\varphi)\in\mathcal{S}\cap\mathbb{B}$ we have $|x-w_2|^2=1-2r\cos(\varphi-2\pi/3)+r^2\le1-r+r^2$, because $\cos(\varphi-2\pi/3)\ge\frac12$, and $|x-w_3|^2=1+2r\cos\varphi+r^2>1$ unless $x=0$. In particular, $|x-w_2|<1$ if $0<|x|<1$, and
%------------------
\begin{equation}
\label{eq:sectorpieces}
  P_1\cap\mathcal{S}=\{x\in\mathcal{S}\cap\mathbb{B}:\ |x-w_0|\le1\},\qquad   T_1\cap\mathcal{S}=\{x\in\mathcal{S}\cap\mathbb{B}:\ |x-w_0|\ge1\}.
\end{equation}
%------------------
Moreover, $\mathcal{S}\cap\operatorname{int}\mathbb{B}$ meets no piece other than $P_1$ and $T_1$, except at the origin; note that the points $rw_1$, $0<r<1$, lie in $\operatorname{int}P_1$.

%-------------------------------------
\subsection{The boundary arcs}
\label{subsec4:arcs}
%-------------------------------------

We use the notation $I_u$, $f_u$, $b_u$, $\ell_u$ of Section~\ref{subsec2:covariogram} for $\K=\R$.

\begin{lemma}
\label{lem:overlap}
Let $u\in S^1$. The chord length function $\ell_u$ is continuous and strictly concave on $I_u$, vanishes at the endpoints of $I_u$, and attains the maximum value $1$. Consequently, for $0<r<1$ there are exactly two points $y_1<y_2$ of $I_u$ with $\ell_u(y_1)=\ell_u(y_2)=r$, and
%------------------
\begin{equation}\label{eq:overlap}
  \R\cap(\R+ru)=\bigl\{yu'+su:\ y_1\le y\le y_2,\ b_u(y)+r\le s\le f_u(y)\bigr\}.
\end{equation}
%------------------
\end{lemma}

\begin{proof}
As an intersection of disks, $\R$ is strictly convex. Hence $f_u$ is concave, $b_u$ is convex, neither of them is affine on any interval, and the two supporting lines of $\R$ parallel to $u$ meet $\R$ in single points. Thus $\ell_u=f_u-b_u$ is continuous and strictly concave on $I_u$ and vanishes at its endpoints. Since $\R-\R=D(0,1)$, no chord of $\R$ is longer than $1$. On the other hand, by \eqref{eq:arcs} and \eqref{eq:normalcones}, $V-v\in\Gamma_V$ for every vertex $V$ and every $v\in N_V$, and the six sets $\pm N_A$, $\pm N_B$, $\pm N_C$ cover $S^1$. Hence $u\in N_V$ or $-u\in N_V$ for some vertex $V$, and then $[V-u,V]$ or $[V,V+u]$, respectively, is a chord of $\R$ of length $1$ parallel to $u$. Thus the maximum of $\ell_u$ is $1$, and for $0<r<1$ the equation $\ell_u(y)=r$ has exactly two solutions $y_1<y_2$, with $\ell_u(y)\ge r$ if and only if $y_1\le y\le y_2$. Finally, the line $yu'+\mathbb{R}u$ meets $\R$ in the points $yu'+su$ with $b_u(y)\le s\le f_u(y)$, and $\R+ru$ in those with $b_u(y)+r\le s\le f_u(y)+r$; these two segments intersect if and only if $\ell_u(y)\ge r$, and then their intersection is given by $b_u(y)+r\le s\le f_u(y)$.
\end{proof}

Throughout the rest of this section we fix $x=re(\varphi)$ with $0<r<1$ and $\pi/3\le\varphi\le\pi/2$, we put $u=e(\varphi)$, so that $x=ru$ and $u'=e(\varphi+\pi/2)$, and we write $I_u=[y_-,y_+]$ and $y_1<y_2$ as in Lemma~\ref{lem:overlap}. We also set
%------------------
\begin{equation*}
  y_A=\langle A,u'\rangle,\qquad y_B=\langle B,u'\rangle,\qquad p_i=y_iu'+f_u(y_i)u\quad(i=1,2).
\end{equation*}
%------------------

\begin{lemma}\label{lem:frontback}
The chords of $\R$ parallel to $u$ have the following properties.
\begin{enumerate}
  \item[(a)] $y_A\le y_B$; the function $\ell_u$ attains its maximum $1$ at $y_A$, and $\ell_u(y_B)=2\cos\varphi$.
  \item[(b)] The front endpoint $yu'+f_u(y)u$ lies on $\Gamma_B$ for $y_-\le y\le y_A$ and on $\Gamma_C$ for $y_A\le y\le y_+$; it equals $A$ for $y=y_A$.
  \item[(c)] The back endpoint $yu'+b_u(y)u$ lies on $\Gamma_A$ for $y_-\le y\le y_B$ and on $\Gamma_C$ for $y_B\le y\le y_+$; it equals $B$ for $y=y_B$.
\end{enumerate}
\end{lemma}

\begin{proof}
As $y$ increases from $y_-$ to $y_+$, the front endpoint moves counterclockwise along $\partial\R$ from the support point with outer normal $-u'=e(\varphi-\pi/2)$ to the support point with outer normal $u'=e(\varphi+\pi/2)$, its outer normals $e(t)$ running through $\varphi-\pi/2\le t\le\varphi+\pi/2$; the back endpoint moves clockwise along the complementary arc of $\partial\R$, its outer normals running through $\varphi+\pi/2\le t\le\varphi+3\pi/2$. Since $\varphi-\pi/2\in[-\pi/6,0]$ and $\varphi+\pi/2\in[5\pi/6,\pi]$, it follows from \eqref{eq:arcs} and \eqref{eq:normalcones} that the front endpoints run from $C$ along $\Gamma_B$ to $A$ and then along $\Gamma_C$, while the back endpoints run from $C$ along $\Gamma_A$ to $B$ and then along $\Gamma_C$. This proves (b) and (c).

Since $u\in N_A$, the segment $[A-u,A]$ is a chord of $\R$ of length $1$ with front endpoint $A$ (see the proof of Lemma~\ref{lem:overlap}), so $\ell_u$ attains its maximum $1$ at $y_A$. Since $\langle e(a),e(b)\rangle=\cos(b-a)$, we have $y_B-y_A=\langle B-A,u'\rangle=\langle e(4\pi/3),e(\varphi+\pi/2)\rangle=\sin(\varphi-\pi/3)\ge0$. Finally, by (b) and (c), the chord over $y_B$ has back endpoint $B$ and front endpoint on $\Gamma_C\subset\partial D(C,1)$. Since $|B-C|=1$, the line $B+\mathbb{R}u$ meets $\partial D(C,1)$ at $B$ and at $B+2\langle C-B,u\rangle u=B+2\cos\varphi\,u$, so $\ell_u(y_B)=2\cos\varphi$.
\end{proof}

\begin{proposition}
\label{prop:structure}
The set $\Omega=\R\cap(\R+x)$ is a disk-polygon, and the arcs of $\partial\Omega$, in counterclockwise order, are as follows.
\begin{enumerate}
  \item[(I)] If $|x-w_0|\ge1$, then $x\in T_1$, and the arcs are the arc of $\partial D(B,1)$ from $p_1$ to $A$, the arc of $\partial D(C,1)$ from $A$ to $p_2$, and the arc of $\partial D(A+x,1)$ from $p_2$ to $p_1$.
  \item[(II)] If $|x-w_0|<1$, then $x\in\operatorname{int}P_1$, and the arcs are the arc of $\partial D(B,1)$ from $p_1$ to $A$, the arc of $\partial D(C,1)$ from $A$ to $p_2$, the arc of $\partial D(C+x,1)$ from $p_2$ to $B+x$, and the arc of $\partial D(A+x,1)$ from $B+x$ to $p_1$.
\end{enumerate}
\end{proposition}

\begin{proof}
By \eqref{eq:sixdisks}, $\Omega$ is the intersection of six unit disks, whose centres are pairwise distinct because $0<|x|<1$, and $\Omega$ has non-empty interior by Lemma~\ref{lem:symmetry}(a); thus $\Omega$ is a disk-polygon. By \eqref{eq:overlap}, $\partial\Omega$ consists of the front endpoints $yu'+f_u(y)u$ and of the translated back endpoints $yu'+(b_u(y)+r)u$, $y_1\le y\le y_2$, which meet at $p_1$ and $p_2$. Increasing $y$ means moving in the direction $u'$, which is obtained from $u$ by a counterclockwise rotation by $\pi/2$; hence $\partial\Omega$ is traversed counterclockwise by following the front endpoints from $p_1$ to $p_2$ and then the translated back endpoints from $p_2$ back to $p_1$.

By Lemma~\ref{lem:frontback}(a), $\ell_u$ attains its maximum $1>r$ at $y_A$, so that $y_1<y_A<y_2$, and $\ell_u$ is strictly decreasing on $[y_A,y_+]$, an interval containing $y_2$ and $y_B$. By Lemma~\ref{lem:frontback}(b), the front endpoints form the arc of $\Gamma_B\subset\partial D(B,1)$ from $p_1$ to $A$, followed by the arc of $\Gamma_C\subset\partial D(C,1)$ from $A$ to $p_2$. Moreover, $y_2\le y_B$ if and only if $r=\ell_u(y_2)\ge\ell_u(y_B)=2\cos\varphi$, that is, since $|x-w_0|^2=1-2r\cos\varphi+r^2$, if and only if $|x-w_0|\ge1$. In this case, by Lemma~\ref{lem:frontback}(c), all translated back endpoints lie on $\Gamma_A+x\subset\partial D(A+x,1)$, which gives the arcs in (I). Otherwise $y_1<y_A\le y_B<y_2$, and the translated back endpoints form the arc of $\Gamma_C+x\subset\partial D(C+x,1)$ from $p_2$ to $B+x$, followed by the arc of $\Gamma_A+x\subset\partial D(A+x,1)$ from $B+x$ to $p_1$, which gives the arcs in (II). Finally, $x\in T_1$ in case (I) by \eqref{eq:sectorpieces}, and $x\in\operatorname{int}P_1$ in case (II) because $|x-w_0|<1$ and $|x-w_2|<1$.
\end{proof}

\begin{corollary}
\label{cor:arcs}
Let $0<|x|<1$. If $x$ lies in the interior of a petal, then $\R\cap(\R+x)$ is bounded by four circular arcs; if $x$ lies in the interior of a curvilinear triangle, it is bounded by three.
\end{corollary}

\begin{proof}
Choose $\gamma\in G$ with $\gamma x\in\mathcal{S}$ (Lemma~\ref{lem:symmetry}(c)). By \eqref{eq:permute}, $\gamma x$ lies in the interior of a petal in the first case and in the interior of a curvilinear triangle in the second; since $\gamma x\in\mathcal{S}\cap\operatorname{int}\mathbb{B}$ and $\gamma x\neq0$, these are $P_1$ and $T_1$, respectively. Hence $|\gamma x-w_0|<1$ in the first case, and $|\gamma x-w_0|>1$ in the second, because the points $x'\in\mathcal{S}\cap\mathbb{B}$ with $|x'-w_0|=1$ lie in $P_1$ by \eqref{eq:sectorpieces}. Thus Proposition~\ref{prop:structure} applies to $\gamma x$, and the assertion follows from Lemma~\ref{lem:symmetry}(b).
\end{proof}

%=================================================
%=================================================
\section{Proof of the main theorem}
\label{sec5:proof}
%-------------------------------------

We now compute the covariogram $g=g_{\R}$. Recall the lens function $L$ from \eqref{eq:lens}, and the petals $P_k$ and curvilinear triangles $T_k$ from Section~\ref{subsec4:symmetry}. Our main result is the following.

\begin{theorem}\label{thm:main}
The covariogram $g$ of the Reuleaux triangle $\R$ of width~$1$ satisfies $g(x)=0$ for $|x|\ge1$, and, for $k\in\mathbb{Z}/6\mathbb{Z}$,
%------------------
\begin{eqnarray*}
  g(x)=
  \begin{cases}
    \Phi^P_k(x):=\dfrac{L(|x|)+L(|x+w_k|)}{2}+\dfrac{\sqrt3}{2}\,\langle x,w_k\rangle-\dfrac{\pi}{3}-\dfrac{\sqrt3}{4}, & x\in P_k,\\[3ex]
    \Phi^T_k(x):=\dfrac{L(|x+w_k|)+L(|x+w_{k+1}|)}{2}+\dfrac{\langle x,w_k+w_{k+1}\rangle}{2\sqrt3}-\dfrac{\pi}{6}, & x\in T_k.
  \end{cases}
\end{eqnarray*}
%------------------
If $\R_h$ is a Reuleaux triangle of width $h>0$ whose vertices form a triangle with sides parallel to $w_0$, $w_1$, $w_2$, then $g_{\R_h}(x)=h^2g(x/h)$.
\end{theorem}

For $x\in\mathcal{S}$ with $0<|x|<1$, Proposition~\ref{prop:structure} lists the centres of the boundary arcs of the disk-polygon $\R\cap(\R+x)$ in counterclockwise order, and Lemma~\ref{lem:centres} computes its area from them. We shall use the identities
%------------------
\begin{equation}
\label{eq:crossids}
\begin{gathered}
  A\times B+B\times C+C\times A=\frac{\sqrt3}{2},\\
  (C-B)\times x=\frac{\langle x,w_1+w_2\rangle}{\sqrt3},\qquad
  (2C-A-B)\times x=\sqrt3\,\langle x,w_1\rangle .
\end{gathered}
\end{equation}
%------------------
The first one expresses that the positively oriented triangle $ABC$ has area $\frac{\sqrt3}4$. The other two follow from $e(t)\times x=\langle x,e(t+\frac\pi2)\rangle$, because $C-B=w_0$, $2C-A-B=w_0+w_5=\sqrt3\,e(-\pi/6)$ and $w_1+w_2=\sqrt3\,e(\pi/2)$.

\begin{proposition}
\label{prop:threearc}
If $x\in T_1\cap\mathcal{S}$ and $0<|x|<1$, then $g(x)=\Phi^T_1(x)$.
\end{proposition}

\begin{proof}
By \eqref{eq:sectorpieces}, $|x-w_0|\ge1$, so by Proposition~\ref{prop:structure}(I) the boundary arcs of $\R\cap(\R+x)$ lie, in counterclockwise order, on circles centred at $B$, $C$ and $A+x$. Consecutive centres are at distances $|C-B|=1$, $|A+x-C|=|x+w_2|$ and $|B-(A+x)|=|x+w_1|$, and by \eqref{eq:crossids}
%-----------------------------
\begin{eqnarray*}
  B\times C+C\times(A+x)+(A+x)\times B &=&A\times B+B\times C+C\times A+(C-B)\times x\\[2ex]
  %---
  &=&\frac{\sqrt3}{2}+\frac{\langle x,w_1+w_2\rangle}{\sqrt3}.
\end{eqnarray*}
%------------------------------------
Hence Lemma~\ref{lem:centres} with $n=3$ gives
%-----------------
\begin{equation*}
  g(x)=\frac{L(1)+L(|x+w_1|)+L(|x+w_2|)}{2}+\frac{\sqrt3}{4}+\frac{\langle x,w_1+w_2\rangle}{2\sqrt3}-\frac{\pi}{2},
\end{equation*}
%-----------------------
which is $\Phi^T_1(x)$, because $L(1)=\frac{2\pi}3-\frac{\sqrt3}2$ by Lemma~\ref{lem:lens}(c).
\end{proof}

\begin{proposition}
\label{prop:fourarc}
If $x\in P_1\cap\mathcal{S}$ and $0<|x|<1$, then $g(x)=\Phi^P_1(x)$.
\end{proposition}

\begin{proof}
By \eqref{eq:sectorpieces}, $|x-w_0|\le1$. Suppose first that $|x-w_0|<1$. By Proposition~\ref{prop:structure}(II), the boundary arcs of $\R\cap(\R+x)$ lie, in counterclockwise order, on circles centred at $B$, $C$, $C+x$ and $A+x$. Consecutive centres are at distances $|C-B|=1$, $|x|$, $|A-C|=1$ and $|x+w_1|$, and by \eqref{eq:crossids}
%-------------------------------
\begin{eqnarray*}
  B\times C+C\times(C+x)+(C+x)\times(A+x)+(A+x)\times B &=& A\times B+B\times C+C\times A+(2C-A-B)\times x\\[2ex]
  %---
  &=&\frac{\sqrt3}{2}+\sqrt3\,\langle x,w_1\rangle.
\end{eqnarray*}
%---------------------------
Hence Lemma~\ref{lem:centres} with $n=4$ gives
%---------------------
\begin{equation*}
  g(x)=L(1)+\frac{L(|x|)+L(|x+w_1|)}{2}+\frac{\sqrt3}{4}+\frac{\sqrt3}{2}\,\langle x,w_1\rangle-\pi,
\end{equation*}
%------------------------------
which is $\Phi^P_1(x)$, because $L(1)+\frac{\sqrt3}4-\pi=-\frac\pi3-\frac{\sqrt3}4$.

Finally, let $|x-w_0|=1$. The covariogram $g=\mathbb{1}_{\R}*\mathbb{1}_{-\R}$ is continuous, as the convolution of a bounded and an integrable function, and $\Phi^P_1$ is continuous on $P_1$. Since $g=\Phi^P_1$ at the points $x'\in\mathcal{S}$ with $0<|x'|<1$ and $|x'-w_0|<1$, which accumulate at $x$, we also have $g(x)=\Phi^P_1(x)$.
\end{proof}

\begin{proof}[Proof of Theorem~\ref{thm:main}]
A Reuleaux triangle $\R_h$ as in the last assertion is a translate of $h\R$ or of $-h\R$, so that assertion follows from Lemma~\ref{lem:invariance}(i) and~(ii), and $g(x)=0$ for $|x|\ge1$ by Lemma~\ref{lem:symmetry}(a). Let $\gamma\in G$. Since $\gamma$ is orthogonal and permutes the vectors $w_0,\dots,w_5$, mapping adjacent ones to adjacent ones, we have $\gamma(P_k)=P_j$ and $\Phi^P_j(\gamma x)=\Phi^P_k(x)$ whenever $\gamma w_k=w_j$. Similarly, $\gamma$ maps $\{w_k,w_{k+1}\}$ onto a pair $\{w_j,w_{j+1}\}$, and then $\gamma(T_k)=T_j$ and $\Phi^T_j(\gamma x)=\Phi^T_k(x)$, because $\Phi^T_k$ is symmetric in $w_k$ and $w_{k+1}$.

Now let $0<|x|<1$, and choose $\gamma\in G$ with $\gamma x\in\mathcal{S}$ (Lemma~\ref{lem:symmetry}(c)). If $x\in P_k$, then $\gamma x\in P_j$ with $\gamma w_k=w_j$, and $j=1$, because $\mathcal{S}\cap\operatorname{int}\mathbb{B}$ meets no petal other than $P_1$ except at the origin. By Lemma~\ref{lem:symmetry}(b) and Proposition~\ref{prop:fourarc}, $g(x)=g(\gamma x)=\Phi^P_1(\gamma x)=\Phi^P_k(x)$. If $x\in T_k$, the same argument with Proposition~\ref{prop:threearc} gives $g(x)=\Phi^T_k(x)$. For $x=0$, Lemma~\ref{lem:lens}(c) gives
%-----------------
\begin{equation*}
\Phi^P_k(0)=\frac12\Bigl(\pi+\frac{2\pi}3-\frac{\sqrt3}2\Bigr)-\frac\pi3-\frac{\sqrt3}4=\frac12(\pi-\sqrt3),\qquad
  \Phi^T_k(0)=L(1)-\frac\pi6=\frac12(\pi-\sqrt3),
\end{equation*}
%------------------------------
which is $g(0)=\lambda_2(\R)$ by \eqref{eq:reuleauxarea}. Finally, $\Phi^P_k$ and $\Phi^T_k$ are continuous on $P_k$ and $T_k$, respectively, and coincide with the continuous function $g$ on the dense subsets $P_k\cap\operatorname{int}\mathbb{B}$ and $T_k\cap\operatorname{int}\mathbb{B}$; hence they coincide with $g$ on all of $P_k$ and $T_k$.
\end{proof}

In particular, the two expressions in Theorem~\ref{thm:main} agree at common points of the pieces, and they vanish on the unit circle. Since $g$ is invariant under $G$, it depends only on $|x|$ and on the angle between $x$ and the nearest of the vectors $w_0,\dots,w_5$; in these variables Theorem~\ref{thm:main} reads as follows.

\begin{corollary}\label{cor:polar}
Let $0<r=|x|<1$, let $\psi\in[0,\pi/6]$ be the angle between $x$ and the nearest of the vectors $w_0,\dots,w_5$, and put
%------------------
\begin{equation*}
  d_1=\sqrt{1+2r\cos\psi+r^2},\qquad d_2=\sqrt{1+2r\cos\bigl(\tfrac\pi3-\psi\bigr)+r^2}.
\end{equation*}
%-----------------------
Then
%------------------
\begin{equation}\label{eq:polar}
  g(x)=
  \begin{cases}
    \dfrac{L(r)+L(d_1)}{2}+\dfrac{\sqrt3}{2}\,r\cos\psi-\dfrac{\pi}{3}-\dfrac{\sqrt3}{4},
      & 0<r\le2\cos\bigl(\frac\pi3+\psi\bigr),\\[3ex]
    \dfrac{L(d_1)+L(d_2)}{2}+\dfrac r2\sin\bigl(\tfrac\pi3+\psi\bigr)-\dfrac{\pi}{6},
      & 2\cos\bigl(\frac\pi3+\psi\bigr)\le r<1.
  \end{cases}
\end{equation}
%------------------
\end{corollary}

\begin{proof}
Both sides are invariant under $G$, which permutes the vectors $w_k$, so we may assume $x\in\mathcal{S}$. Then the nearest of the vectors $w_k$ is $w_1$, and $x=re(\frac\pi3+\psi)$. Hence $|x+w_1|=d_1$, $|x+w_2|=d_2$, $\langle x,w_1\rangle=r\cos\psi$ and $\langle x,w_1+w_2\rangle/(2\sqrt3)=\frac r2\langle e(\frac\pi3+\psi),e(\frac\pi2)\rangle=\frac r2\sin(\frac\pi3+\psi)$. Since $|x-w_0|^2=1-2r\cos(\frac\pi3+\psi)+r^2$, \eqref{eq:sectorpieces} shows that $x\in P_1$ if and only if $r\le2\cos(\frac\pi3+\psi)$, and Theorem~\ref{thm:main} gives \eqref{eq:polar}.
\end{proof}

%=================================================
%=================================================
\section{Regularity and behavior near the boundary of the support}
\label{sec6:properties}
%-------------------------------------

We keep the notation $\Phi^P_k$, $\Phi^T_k$ of Theorem~\ref{thm:main}.

\begin{theorem}
\label{thm:properties}
Let $u$ be a unit vector, and let $\psi\in[0,\pi/6]$ be the angle between $u$ and the nearest of the vectors $w_0,\dots,w_5$.
\begin{enumerate}
  \item[(a)] $g$ is smooth in the interior of each petal and of each curvilinear triangle and continuously differentiable on $\mathbb{R}^2\setminus\{0\}$, but its second derivatives are discontinuous across the boundary arcs of the petals in the punctured disk $0<|x|<1$.
  \item[(b)] As $r\to1^-$,
  %------------
  \begin{equation*}
    g(ru)\sim
    \begin{cases}
      \dfrac{\sqrt3}{4\sin\psi\,\cos(\psi+\pi/6)}\,(1-r)^2,
        & 0<\psi\le\pi/6,\\[2.5ex]
      \dfrac23\,(1-r)^{3/2}, & \psi=0.
    \end{cases}
  \end{equation*}
  %---
\end{enumerate}
\end{theorem}

Thus $g$ vanishes quadratically at the boundary of its support except in the six directions $w_k$ parallel to the sides of $ABC$, where the order of vanishing is $3/2$. The coefficient of $(1-r)^2$ tends to infinity as $\psi\downarrow0$, so the quadratic behavior is not uniform in $u$. For $\psi=\pi/6$, that is, in the directions of the vertices and in the opposite directions, the coefficient equals $\sqrt3$: there $\R\cap(\R+ru)$ is, to leading order, an isosceles triangle with apex angle $2\pi/3$ and height $1-r$. For comparison, by \eqref{eq:disk} the covariogram of the disk of diameter $1$ equals $\frac14L(2|x|)$, and by Lemma~\ref{lem:lens}(d) it vanishes like $\frac{2\sqrt2}{3}(1-r)^{3/2}$ in every direction.

\medskip

For $c\in\mathbb{R}^2$, the function $x\mapsto L(|x-c|)$ is smooth where $0<|x-c|<2$. Writing $\rho=|x-c|$ and $n=(x-c)/\rho$, Lemma~\ref{lem:lens}(c) gives
%------------------
\begin{equation}\label{eq:Lderivs}
  \nabla L(|x-c|)=-\sqrt{4-\rho^2}\;n,\qquad
  \partial_v^2L(|x-c|)=\frac{\rho\,\langle n,v\rangle^2}{\sqrt{4-\rho^2}}-\frac{\sqrt{4-\rho^2}}{\rho}\bigl(1-\langle n,v\rangle^2\bigr)
\end{equation}
%------------------
for every unit vector $v$, where $\partial_v^2$ denotes the second derivative in the direction~$v$. We shall also use the identity
%------------------
\begin{equation}\label{eq:sinidentity}
  -\sin\frac{a-b}{2}\;e\Bigl(\frac{a+b}{2}\Bigr)=\frac12\Bigl(e\bigl(a+\tfrac\pi2\bigr)-e\bigl(b+\tfrac\pi2\bigr)\Bigr),\qquad a,b\in\mathbb{R},
\end{equation}
%------------------
which is the second identity in \eqref{eq:etrig} with $a$ and $b$ replaced by $a+\frac\pi2$ and $b+\frac\pi2$; for $a=0$ and $b=2t$ it becomes $\sin t\;e(t)=\frac12\bigl(e(\frac\pi2)+e(2t-\frac\pi2)\bigr)$.

\begin{lemma}
\label{lem:jump}
Let $x=re(\varphi)$ with $\pi/3<\varphi<\pi/2$ and $r=2\cos\varphi$, so that $x$ lies on the common boundary of $P_1$ and $T_1$, and let $u=e(\varphi)$. Then $\nabla\Phi^P_1(x)=\nabla\Phi^T_1(x)$, and
%------------------
\begin{equation*}
  \partial_u^2\Phi^T_1(x)-\partial_u^2\Phi^P_1(x)=\frac{\sqrt3}{4}\,\frac{\cot\varphi}{\sin(2\varphi-\pi/3)}>0 .
\end{equation*}
%------------------
\end{lemma}

\begin{proof}
The terms $\frac12L(|x+w_1|)$ cancel in $\Phi^T_1-\Phi^P_1$, and since $\frac{w_1+w_2}{2\sqrt3}-\frac{\sqrt3}2w_1=\frac12e(\frac\pi2)-\frac{\sqrt3}2e(\frac\pi3)=-\frac12e(\frac\pi6)$, we have
%-----------------
\begin{equation*}
  \Phi^T_1(x)-\Phi^P_1(x)=\tfrac12L(|x+w_2|)-\tfrac12L(|x|)-\tfrac12\langle x,e(\pi/6)\rangle+\mathrm{const}.
\end{equation*}
%-----------------------
At our point, $|x|=2\cos\varphi$, and $x+w_2=e(2\varphi)+e(0)+e(\frac{2\pi}3)=e(2\varphi)+e(\frac\pi3)=2\cos(\varphi-\frac\pi6)\,e(\varphi+\frac\pi6)$. Thus \eqref{eq:Lderivs} applies with $\rho=2\cos\varphi$, $\sqrt{4-\rho^2}=2\sin\varphi$, $n=e(\varphi)$ for $c=0$, and with $\rho=2\cos(\varphi-\frac\pi6)$, $\sqrt{4-\rho^2}=2\sin(\varphi-\frac\pi6)$, $n=e(\varphi+\frac\pi6)$ for $c=-w_2$. Hence
%------------------
\begin{equation*}
  \nabla(\Phi^T_1-\Phi^P_1)(x)=-\sin\bigl(\varphi-\tfrac\pi6\bigr)\,e\bigl(\varphi+\tfrac\pi6\bigr)+\sin\varphi\;e(\varphi)-\tfrac12e\bigl(\tfrac\pi6\bigr).
\end{equation*}
%--------------------
By the special case of \eqref{eq:sinidentity}, $\sin\varphi\,e(\varphi)=\frac12\bigl(e(\frac\pi2)+e(2\varphi-\frac\pi2)\bigr)$ and, after a rotation by $\pi/3$, $\sin(\varphi-\frac\pi6)\,e(\varphi+\frac\pi6)=\frac12\bigl(e(\frac{5\pi}6)+e(2\varphi-\frac\pi2)\bigr)$. Since $e(\frac\pi2)-e(\frac{5\pi}6)=e(\frac\pi6)$, the gradient vanishes.

For the second derivatives in the direction $u=e(\varphi)$ we have $\langle n,u\rangle=1$ for $c=0$ and $\langle n,u\rangle=\cos\frac\pi6=\frac{\sqrt3}2$ for $c=-w_2$, so by \eqref{eq:Lderivs}, with $\alpha=\varphi-\frac\pi6$,
%_------------------
\begin{equation*}
  \partial_u^2(\Phi^T_1-\Phi^P_1)(x)=\frac12\Bigl(\frac34\cot\alpha-\frac14\tan\alpha-\cot\varphi\Bigr).
\end{equation*}
%--------------------
Now $\frac34\cot\alpha-\frac14\tan\alpha=\frac{1+2\cos2\alpha}{2\sin2\alpha}=\frac{2\cos\varphi\cos(\varphi-\pi/3)}{\sin(2\varphi-\pi/3)}$ and $2\cos(\varphi-\frac\pi3)\sin\varphi-\sin(2\varphi-\frac\pi3)=\sin\frac\pi3$, so that
%-------------------------------
\begin{eqnarray*}
  \frac34\cot\alpha-\frac14\tan\alpha-\cot\varphi
  =\cos\varphi\;\frac{2\cos(\varphi-\frac\pi3)\sin\varphi-\sin(2\varphi-\frac\pi3)}{\sin(2\varphi-\frac\pi3)\,\sin\varphi}
  =\frac{\sqrt3}{2}\,\frac{\cot\varphi}{\sin(2\varphi-\pi/3)} .
\end{eqnarray*}
%------------------------
This is positive, because $\cot\varphi>0$ and $2\varphi-\pi/3\in(\pi/3,2\pi/3)$.
\end{proof}

\begin{proof}[Proof of Theorem~\ref{thm:properties}(a)]
By Lemma~\ref{lem:lens}(c), $L$ is smooth on $[0,2)$, and since $L(2)=0$ and $L'(d)\to0$ as $d\uparrow2$, its extension by $0$ to $[0,\infty)$ is continuously differentiable; we use this extension below. Then $\Phi^P_k$ is continuously differentiable on $\mathbb{R}^2\setminus\{0,-w_k\}$ and smooth on $\{0<|x|<1\}$, and $\Phi^T_k$ is continuously differentiable on $\mathbb{R}^2\setminus\{-w_k,-w_{k+1}\}$ and smooth on $\{|x|<1\}$, because $0<|x+w_j|<2$ for $|x|<1$. By Theorem~\ref{thm:main}, $g$ coincides with $\Phi^P_k$ on $P_k$, with $\Phi^T_k$ on $T_k$, and with $0$ on $\{|x|\ge1\}$; in particular, $g$ is smooth in the interior of each piece.

In the punctured disk $0<|x|<1$, two different pieces meet only along a boundary arc of a petal. By the equivariance $\Phi^P_j(\gamma x)=\Phi^P_k(x)$, $\Phi^T_j(\gamma x)=\Phi^T_k(x)$ established in the proof of Theorem~\ref{thm:main}, it suffices to consider the arc $\{2\cos\varphi\,e(\varphi):\ \pi/3<\varphi<\pi/2\}$ separating $P_1$ and $T_1$ in $\mathcal{S}$, where the gradients agree by Lemma~\ref{lem:jump}. On the unit circle all gradients vanish. Indeed, for $x=e(\varphi)\in T_1$, $\pi/3\le\varphi\le2\pi/3$, we have $|x+w_1|=2\cos\frac{\varphi-\pi/3}2$ and $|x+w_2|=2\cos\frac{2\pi/3-\varphi}2$, and \eqref{eq:Lderivs} together with \eqref{eq:sinidentity} gives
%-----------------
\begin{equation*}
\nabla\Phi^T_1(x)=\tfrac12\bigl(e(\varphi+\tfrac\pi2)-e(\tfrac{5\pi}6)\bigr)-\tfrac12\bigl(e(\varphi+\tfrac\pi2)-e(\tfrac{7\pi}6)\bigr)+\tfrac12e(\tfrac\pi2)=0,
\end{equation*}
%-------------------
while $\nabla\Phi^P_1(w_1)=\frac12L'(1)\,w_1+\frac12L'(2)\,w_1+\frac{\sqrt3}2w_1=0$ by Lemma~\ref{lem:lens}(c); by symmetry, the same holds for all pieces. A continuous function that coincides, on each of finitely many relatively closed sets covering an open set $U$, with a function that is continuously differentiable on a neighborhood of that set, such that these functions have equal gradients on the intersections of the sets, is continuously differentiable on $U$. Applying this with $U=\mathbb{R}^2\setminus\{0\}$ and the sets $P_k\setminus\{0\}$, $T_k\setminus\{0\}$ and $\{|x|\ge1\}$, we obtain $g\in C^1(\mathbb{R}^2\setminus\{0\})$.

Finally, by Lemma~\ref{lem:jump}, at every point of the arc separating $P_1$ and $T_1$ in $\mathcal{S}$, the one-sided second derivatives of $g$ in the radial direction are different; by symmetry, the same holds on all boundary arcs of the petals in $0<|x|<1$.
\end{proof}

\begin{proof}[Proof of Theorem~\ref{thm:properties}(b)]
By symmetry we may assume that $u=e(\frac\pi3+\psi)$ lies in $\mathcal{S}$, and we put $\varepsilon=1-r$. For $c\in(-1,1)$ and $d(r)=\sqrt{1+2cr+r^2}$ we have $0<d(1)<2$, and Lemma~\ref{lem:lens}(c) gives $\frac{d}{dr}L(d(r))=-(r+c)\sqrt{4-d(r)^2}/d(r)$ and, by a direct computation,
%------------------
\begin{equation}\label{eq:Lr1}
  \frac{d}{dr}L\bigl(d(r)\bigr)\Big|_{r=1}=-\sqrt{1-c^2},\qquad
  \frac{d^2}{dr^2}L\bigl(d(r)\bigr)\Big|_{r=1}=\frac{2c}{\sqrt{1-c^2}} .
\end{equation}
%------------------

Let $0<\psi\le\pi/6$. Since $2\cos(\frac\pi3+\psi)<1$, the second case of \eqref{eq:polar} applies for $r$ close to $1$. Its right-hand side $\eta(r)=\frac12L(d_1)+\frac12L(d_2)+\frac r2\sin(\frac\pi3+\psi)-\frac\pi6$, in which $d_1$ and $d_2$ are of the form $d(r)$ with $c=\cos\psi\in(0,1)$ and $c=\cos(\frac\pi3-\psi)\in(0,1)$, is smooth near $r=1$, and $\eta(1)=g(u)=0$ by continuity. By \eqref{eq:Lr1},
%--------------------------
\begin{align*}
  \eta'(1)&=-\tfrac12\sin\psi-\tfrac12\sin\bigl(\tfrac\pi3-\psi\bigr)+\tfrac12\sin\bigl(\tfrac\pi3+\psi\bigr)=0,\\
  \eta''(1)&=\cot\psi+\cot\bigl(\tfrac\pi3-\psi\bigr)=\frac{\sin(\pi/3)}{\sin\psi\,\sin(\frac\pi3-\psi)} .
\end{align*}
%-----------------------------
Since $\sin(\frac\pi3-\psi)=\cos(\psi+\frac\pi6)$, Taylor's formula gives $g(ru)=\eta(r)=\frac{\sqrt3}{4\sin\psi\cos(\psi+\pi/6)}\,\varepsilon^2+O(\varepsilon^3)$.

Let $\psi=0$. Then $2\cos\frac\pi3=1$, so the first case of \eqref{eq:polar} applies for all $0<r<1$, with $d_1=1+r$, and $g(ru)=\frac12L(1+r)+H(r)$ with $H(r)=\frac12L(r)+\frac{\sqrt3}2r-\frac\pi3-\frac{\sqrt3}4$. The function $H$ is smooth near $r=1$, with $H(1)=\frac12L(1)+\frac{\sqrt3}4-\frac\pi3=0$ and $H'(1)=\frac12L'(1)+\frac{\sqrt3}2=0$; hence $H(r)=O(\varepsilon^2)$. By Lemma~\ref{lem:lens}(d), $\frac12L(1+r)=\frac12L(2-\varepsilon)=\frac23\varepsilon^{3/2}+O(\varepsilon^{5/2})$, so $g(ru)=\frac23\varepsilon^{3/2}+O(\varepsilon^2)$.
\end{proof}

%=================================================
%=================================================
\section{Orientation-dependent chord length distributions}
\label{sec7:chordlength}
%-------------------------------------

Let $u\in S^1$. In the notation of Section~\ref{subsec2:covariogram} for $\K=\R$, the interval $I_u$ has length $\lambda_1(\R|u^\perp)=1$, because $\R$ has constant width $1$. Let $Y$ be a random variable uniformly distributed on $I_u$. The orientation-dependent chord length distribution function in \eqref{eq:chordrelation} is the distribution function
%--------------------
\begin{equation*}
  F_{\R}(u,r)=\mathbb{P}\bigl(\ell_u(Y)\le r\bigr)
\end{equation*}
%------------------------
of the length of the chord of $\R$ on the random line $Yu'+\mathbb{R}u$.

\begin{lemma}\label{lem:chorddist}
Let $u\in S^1$. Then $F_{\R}(u,\cdot)$ is continuous, $F_{\R}(u,r)=0$ for $r\le0$, $F_{\R}(u,r)=1$ for $r\ge1$, and
%------------------
\begin{equation}\label{eq:Fderiv}
  F_{\R}(u,r)=1+\frac{d}{dr}\,g(ru),\qquad 0<r<1 .
\end{equation}
%------------------
\end{lemma}

\begin{proof}
By Lemma~\ref{lem:overlap}, $\ell_u$ is strictly concave on $I_u$, takes values in $[0,1]$, and vanishes only at the endpoints of $I_u$. Hence each level set $\{\ell_u=r\}$ has at most two points, so that $F_{\R}(u,\cdot)$ is continuous, and $F_{\R}(u,0)=0$ and $F_{\R}(u,1)=1$. By Lemma~\ref{lem:chords} and $\lambda_1(\R|u^\perp)=1$, the right derivative of $r\mapsto g(ru)$ equals $-\bigl(1-F_{\R}(u,r)\bigr)$, and by Theorem~\ref{thm:properties}(a) the function $r\mapsto g(ru)$ is continuously differentiable on $(0,1)$, so this is its derivative.
\end{proof}

\begin{corollary}\label{cor:chords}
Let $u\in S^1$, let $\psi\in[0,\pi/6]$ be the angle between $u$ and the nearest of the vectors $w_0,\dots,w_5$, and let $0\le r\le1$. Put $c_1=\cos\psi$, $c_2=\cos\bigl(\frac\pi3-\psi\bigr)$ and, for $i=1,2$,
%-------------
\begin{equation*}
  d_i=\sqrt{1+2c_ir+r^2},\qquad q_i=\frac{(r+c_i)\sqrt{4-d_i^2}}{2d_i}.
\end{equation*}
%----------------
Then
%------------------
\begin{equation}\label{eq:chorddist}
  1-F_{\R}(u,r)=
  \begin{cases}
    \tfrac12\sqrt{4-r^2}+q_1-\tfrac{\sqrt3}{2}\,c_1,
      & r\le2\cos\bigl(\tfrac\pi3+\psi\bigr),\\[1.5ex]
    q_1+q_2-\tfrac12\sin\bigl(\tfrac\pi3+\psi\bigr),
      & r\ge2\cos\bigl(\tfrac\pi3+\psi\bigr).
  \end{cases}
\end{equation}
%------------------
In particular, the orientation-dependent chord length distribution functions of $\R$ are piecewise algebraic.
\end{corollary}

\begin{proof}
By \eqref{eq:Fderiv}, $1-F_{\R}(u,r)=-\frac{d}{dr}g(ru)$ for $0<r<1$. We differentiate \eqref{eq:polar} with respect to $r$, using $L'(d)=-\sqrt{4-d^2}$ (Lemma~\ref{lem:lens}(c)) and $\frac{d}{dr}d_i=(r+c_i)/d_i$; this gives $-\frac{d}{dr}\frac12L(d_i)=q_i$ and $-\frac{d}{dr}\frac12L(r)=\frac12\sqrt{4-r^2}$, and \eqref{eq:chorddist} follows for $0<r<1$, $r\ne2\cos(\frac\pi3+\psi)$. At $r=2\cos(\frac\pi3+\psi)$ both expressions agree, because $r\mapsto g(ru)$ is continuously differentiable on $(0,1)$. At $r=0$ and $r=1$ the applicable expressions take the values $1$ and $0$, in accordance with Lemma~\ref{lem:chorddist}.
\end{proof}

%=================================================
\section{Conclusion}
\label{sec8:conclusion}

Every planar convex body of constant width $h$ has the same difference body $D(0,h)$ (Lemma~\ref{lem:support}), and by \eqref{eq:chordrelation} its covariogram decreases with slope $-h$ in every direction at the origin. The covariograms of all such bodies therefore share their support and their radial slope at the origin, and they are distinguished only by finer features. For the disk these features are classical, see \eqref{eq:disk}; in this paper we have determined them for the Reuleaux triangle.

The answer turns out to be simple. The support of $g_{\R_h}$ splits into six lens-shaped petals and six curvilinear triangles, and on each of these twelve pieces the covariogram is half the sum of two lens areas plus an affine function of $x$ (Theorem~\ref{thm:main}). The formula involves nothing beyond arccosines and square roots, and it is invariant under a dihedral group of order $12$, twice as large as the symmetry group of $\R_h$. The key to this simplicity is Lemma~\ref{lem:centres}: the area of an intersection of congruent disks depends only on the centres of its boundary arcs, taken in cyclic order, through the signed area of the polygon they form and the areas of the lenses cut out by consecutive pairs of disks. Once the boundary arcs of $\R\cap(\R+x)$ are known (Proposition~\ref{prop:structure}), the covariogram can be written down directly.

The finer structure of $g$ reflects the three vertices of $\R$. The covariogram is continuously differentiable away from the origin, but its second derivatives jump across the boundary arcs of the petals (Theorem~\ref{thm:properties}(a)). These twelve arcs are translates of the boundary arcs of $\R$ and of $-\R$; as $x$ crosses one of them, a vertex of $\R+x$ crosses $\partial\R$ or a vertex of $\R$ crosses $\partial(\R+x)$, and the number of boundary arcs of $\R\cap(\R+x)$ changes between four and three (Corollary~\ref{cor:arcs}). The vertices also govern the behavior at the edge of the support. In most directions, $\R\cap(\R+x)$ shrinks to a small, nearly triangular region at a vertex, and $g$ vanishes quadratically. In the six directions parallel to the sides of $ABC$, it is instead, to leading order, half of a thin lens bounded by an arc of $\partial\R$ and an arc of $\partial(\R+x)$, and $g$ vanishes to order $3/2$, as the covariogram of a disk does in every direction (Theorem~\ref{thm:properties}(b)). Through \eqref{eq:chordrelation}, all of this translates into explicit, piecewise algebraic chord length distributions (Corollary~\ref{cor:chords}).

Two directions for further work suggest themselves. First, Lemma~\ref{lem:centres} applies to every intersection of finitely many congruent disks, so the covariograms of other such bodies, regular Reuleaux polygons in particular, can be computed in the same way once the combinatorial structure of $\K\cap(\K+x)$ is understood. Second, since $\R_h$ has constant width, the chord length distribution with respect to isotropic uniform random lines and the distribution of the distance between two independent uniform random points of $\R_h$ are obtained by averaging the formulas of this paper over all directions; it would be interesting to know whether they, too, admit closed forms.

%=================================================
\bibliographystyle{plain} 
\bibliography{references.bib}
\end{document}